\documentclass[10pt,twoside]{article}
\usepackage[T1]{fontenc}
\usepackage{lmodern}
\usepackage[margin=1in]{geometry}
\usepackage{mathtools,amssymb,amsthm}
\usepackage{needspace}
\usepackage[hidelinks]{hyperref}
\newcommand*{\LeanRepositoryURL}{https://github.com/chenzb911/aks-spanning-trees}
\newcommand*{\LeanRevision}{281faa0951b0c1de74a15b417186998d145f3b43}

\hypersetup{
  pdftitle={On the Alon--Krivelevich--Sudakov Conjecture for Spanning Trees},
  pdfauthor={Zhengbo Chen and Xiao-Dong Zhang},
  pdfsubject={The Alon--Krivelevich--Sudakov conjecture for spanning trees},
  hypertexnames=false
}

\newtheorem*{conjecture}{Conjecture}
\newtheorem{theorem}{Theorem}
\newtheorem{lemma}[theorem]{Lemma}
\newtheorem{auxlemma}{Lemma}[section]
\newcommand{\E}{\mathbb E}
\newcommand{\ind}{\mathbf{1}}
\DeclareMathOperator{\Emb}{Emb}
\DeclareMathOperator{\girth}{girth}

\allowdisplaybreaks[1]
\title{On the Alon--Krivelevich--Sudakov\\
       Conjecture for Spanning Trees}
\author{Zhengbo Chen and Xiao-Dong Zhang\\[0.5ex]
  \small School of Mathematical Sciences, MOE-LSC, SHL-MAC,\\
  \small Shanghai Jiao Tong University, Shanghai 200240, China\\
  \small Corresponding author: Xiao-Dong Zhang,
  \href{mailto:xiaodong@sjtu.edu.cn}{\nolinkurl{xiaodong@sjtu.edu.cn}}}
\date{}

\begin{document}
\pagestyle{myheadings}
\markboth{Z. Chen and X.-D. Zhang}{The Alon--Krivelevich--Sudakov conjecture for spanning trees}
\maketitle

\begin{abstract}
Let $G$ be a simple $d$-regular graph on $n$ vertices with $d>0$ and
adjacency eigenvalues $d=\lambda_1\ge\cdots\ge\lambda_n$.
Write $\lambda(G)=\max_{2\le i\le n}|\lambda_i|$.
We prove the conjecture of Alon, Krivelevich and Sudakov on spanning
trees in pseudorandom graphs. There is an absolute constant $C>0$
such that, for every integer $\Delta\ge2$, if $d/\lambda(G)\ge C\Delta^4$,
then $G$ contains every $n$-vertex tree of maximum degree at most
$\Delta$.
\end{abstract}

\setlength{\abovedisplayskip}{8pt plus 2pt minus 4pt}
\setlength{\belowdisplayskip}{\abovedisplayskip}

\par

\section{Introduction}\label{sec:introduction}

Let $\mathcal T(n,\Delta)$ denote the family of all $n$-vertex trees
of maximum degree at most $\Delta$. A graph is
$\mathcal T(n,\Delta)$-universal if it contains every member of
$\mathcal T(n,\Delta)$ as a subgraph.

Let $G$ be a simple $d$-regular graph on $n$ vertices with
$d>0$, and let $d=\lambda_1\ge\cdots\ge\lambda_n$ be the
eigenvalues of its adjacency matrix $A_G$, counted with multiplicity.
Write
\[
 \lambda(G)=\max_{2\le i\le n}|\lambda_i|.
\]
We call $G$ an $(n,d,\lambda)$-graph if $\lambda(G)\le\lambda$.

For nearly spanning trees, Alon, Krivelevich and
Sudakov~\cite[Theorem~1.2]{AKS} proved that, for $\Delta\ge2$ and
$0<\varepsilon<1/2$, the condition
\[
 \frac{d}{\lambda(G)}\ge
 \frac{160\Delta^{5/2}\log(2/\varepsilon)}{\varepsilon}
\]
ensures that $G$ contains every member of
$\mathcal T(\lfloor(1-\varepsilon)n\rfloor,\Delta)$. Their argument
uses a rooted version of the Friedman--Pippenger
theorem~\cite{FriedmanPippenger}. Balogh, Csaba, Pei and
Samotij~\cite[Theorem~5]{BCPS} reduced the sufficient ratio to
$\sqrt{8\Delta}/\varepsilon$ (see \cite[Theorem~1.3]{HY}).

Alon, Krivelevich and Sudakov also asked whether a ratio depending
only on $\Delta$ suffices for spanning trees. We use the formulation
of \cite[Question~1.1]{HMMP}.

\begin{conjecture}\textup{\cite[Section~6, pp.~642--643]{AKS}}
For every integer $\Delta\ge2$ there is a constant $C_\Delta>0$
such that every $(n,d,\lambda)$-graph with $d>0$ and
$\lambda\le d/C_\Delta$ is $\mathcal T(n,\Delta)$-universal.
\end{conjecture}

For sufficiently large $n$, Han and Yang~\cite[Theorem~1.4]{HY}
proved universality under the condition
$d/\lambda(G)\ge 2\Delta^{5\sqrt{\log n}}$. For fixed $\Delta$,
Hyde, Morrison, M\"uyesser and Pavez-Sign\'e~\cite[Theorem~1.2]{HMMP}
reduced the required ratio to $C_\Delta\log^3 n$ using sorting
networks. Pavez-Sign\'e~\cite[Theorem~4.2]{PS} proved that if $d$ is
sufficiently large and $d/\lambda(G)\ge C_\Delta$, then $G$ contains
every tree in $\mathcal T(n,\Delta)$ with at least
$K_\Delta\lambda(G)n/d$ leaves.

When $\Delta=2$, the conjecture asks for a Hamilton path.
Following work of Krivelevich and Sudakov~\cite{KS} and Glock,
Munh\'a Correia and Sudakov~\cite{GMS}, Dragani\'c et
al.~\cite[Theorem~1.5]{DMMPS} proved that an absolute constant ratio
suffices for a Hamilton cycle.

We prove the following quantitative form of the conjecture.

\begin{theorem}\label{main}
There is an absolute constant $C>0$ such that, for every integer
$\Delta\ge2$, if
\[
 \lambda(G)\le d/(C\Delta^4),
\]
then $G$ contains every $n$-vertex tree of maximum degree at most
$\Delta$.
\end{theorem}

Thus one may take $C_\Delta=C\Delta^4$. We count embeddings in a
regular spanning subgraph $H$ of $G$ of degree $2D+O(\sqrt D)$.
The construction in Subsection~\ref{host} controls both $\lambda(H)$
and the number of cycles through each vertex. We use these bounds
to estimate the probability that a walk returns to its starting
vertex with a different lift to the universal cover.

In Section~\ref{sec:preliminaries} we adapt the centred expansion
and vertex deletion argument of Han and Zhan~\cite[Sections~3.1 and~5.2.2--5.2.3]{HZ}.
Integration accounts for the ways of extending a partial injection
to a bijection. To estimate the error in the deletion identity, we
group the components of a forest into layers and encode their
intersections by a tree. In Section~\ref{sec:main-proof} we bound
the resulting sum over legal labelings in two ways. The geometric
mean of the bounds saves a factor of order $D^{-1/4}$ per edge
against $O(\Delta)$ choices. This is where the fourth power of
$\Delta$ enters the proof.

\section{Preliminaries}\label{sec:preliminaries}

\subsection{A regular spanning subgraph}\label{sec:host-statement}

Let $\ind$ be the all-ones vector and put $\Pi=\ind\ind^{\mathsf T}/n$.
We use counting measure and write $\|\cdot\|$ for the Euclidean
operator norm. For any $r$-regular graph $J$ on $n$ vertices,
\[
 \lambda(J)=\|A_J-r\Pi\|=\bigl\|A_J|_{\ind^\perp}\bigr\|.
\]
Indeed, subtracting $r\Pi$ replaces one copy of the eigenvalue $r$
by $0$ and leaves the restriction to $\ind^\perp$ unchanged.
Throughout the proof, $C$ denotes an absolute constant whose value
may change from line to line.

Write $N_s^J(v)$ for the number of simple cycles of length $s$ in $J$
starting at $v$, counted in both directions. The next lemma is proved
in Subsection~\ref{host}.

\Needspace{10\baselineskip}
\begin{lemma}\label{regular}
Let $D$ be a sufficiently large integer with
$\lambda(G)/d\le 1/(100D)$, and put $g=\log_{240D}n$.
Then $G$ has a $d_H$-regular spanning subgraph $H$ such that
\[
 d_H=2D+O(\sqrt D),\qquad \girth(H)>g,\qquad
 \lambda(H)/d_H\le C/\sqrt D .
\]
For every vertex $v$ and every integer $g<s\le n$,
\[
 N_s^H(v)\le (CD)^s/n+(C\log D)^s .
\]
\end{lemma}

Fix $H$ as in Lemma~\ref{regular} and identify its vertex set with
$[n]$. Put $P=A_H/d_H$ and $W=P-\Pi$. For a sufficiently large
absolute constant $C_0$ we have
\[
 \max\{\|W\|,2/\sqrt{d_H}\}\le \delta:=C_0/\sqrt D<1.
\]
Here $P$ is the transition matrix of the simple random walk on $H$.

\subsection{The embedding integral and the deletion identity}\label{deletion}

Fix $T\in\mathcal T(n,\Delta)$ and write $\Emb(T,H)$ for the set
of adjacency-preserving bijections from $V(T)$ to $[n]$.
A \emph{piece} is an injection $f:V(S)\to[n]$ for a nontrivial
subtree $S$ of $T$, with weight
$w(f)=n^{-1}\prod_{uv\in E(S)}W_{f(u)f(v)}$.
A family $L$ is compatible if both its domains and its images are
pairwise disjoint. Denote their respective unions by
$D_L,Y_L$, and set $w(L)=\prod_{f\in L}w(f)$. For $A\subseteq V(T)$
and $B\subseteq[n]$ let
\[
 F_A(s;B)=\sum_{L:\,D_L\subseteq A,\,Y_L\cap B=\varnothing}
                w(L)s^{|A\setminus D_L|},\qquad F_A(s)=F_A(s;\varnothing),
\]
summing over compatible families, including the empty one.

\begin{auxlemma}\label{lem:integral}
The number of embeddings satisfies
\begin{equation}\label{integral}
 \int_0^\infty e^{-t}F_{V(T)}(t/n)\,dt
 =n^{-n}\sum_{\pi:V(T)\overset{\sim}{\to}[n]}
   \prod_{uv\in E(T)}(1+nW_{\pi(u)\pi(v)})
 =\frac{|\Emb(T,H)|}{n d_H^{n-1}} .
\end{equation}
\end{auxlemma}
\begin{proof}
Expand the product over edge sets of $T$. Fix a forest with $v$
incident vertices and $q$ nontrivial components, and an injection
on those vertices. Its $v-q$ edges give a factor $n^{v-q}$ in the
expansion. On the left,
$\int_0^\infty e^{-t}t^{n-v}\,dt=(n-v)!$ counts the extensions to a
bijection and $n^{-q}n^{-(n-v)}=n^{-n}n^{v-q}$. The last equality
uses $1+nW_{ij}=nP_{ij}$.
\end{proof}

\begin{lemma}\label{peel}
For $x\in A$, suppressing the argument $s$, we have
\[
 F_A=sF_{A\setminus\{x\}}+\sum_{x\in U\subseteq A}k_{x,U}F_{A\setminus U}.
\]
Here $k_{x,U}$ sums $(-1)^{q-1}\prod_f w(f)$ over sequences of
layers with $q$ pieces in all, for all $q\ge1$. The domains partition
$U$. Each layer is a nonempty set of pieces with disjoint images.
The first is a single piece covering $x$. The image of each later piece
meets the union of the images in the preceding layer. With $a=1/16$, the condition
$\sum_{U\ni x}|k_{x,U}|a^{-|U|}\le1$ for every $x$ implies that $T$ embeds in $H$.
\end{lemma}
\begin{proof}
A family leaving $x$ uncovered contributes to $sF_{A\setminus\{x\}}$.
If $f$ covers $x$, the remaining sum is $F_{A\setminus D_{\{f\}}}(s;Y_{\{f\}})$.
To remove the forbidden set, iterate
\[
 F_A(s;B)=\sum_{L:\,D_L\subseteq A}(-1)^{|L|}w(L)F_{A\setminus D_L}(s;Y_L),
\]
where each piece of $L$ must meet $B$ in its image. This is inclusion--exclusion
within each compatible family, marking any subset of the pieces meeting $B$.
A family with $b$ pieces meeting $B$ therefore has multiplier $(1-1)^b$.
Each nonempty choice gives the next layer and removes its domain.
The empty choice ends the iteration with no forbidden labels.

For $s\ge2a$, induction from $F_\varnothing=1$ gives
$F_A/F_{A\setminus\{x\}}\ge s-a\ge a$. Indeed, deleting the vertices
of $U\setminus\{x\}$ in turn bounds the error from $s$ by
$\sum_U|k_{x,U}|a^{1-|U|}\le a$. For $0\le s\le2a$ a second induction gives
\[
 |F_A|\le (s+a)^{|A|-1}
  \left(s+\sum_U |k_{x,U}|(s+a)^{1-|U|}\right)\le (s+a)^{|A|}.
\]
Multiplying the first set of ratio bounds along a deletion order gives
$F_{V(T)}(s)\ge(s-a)^n$ for $s\ge2a$. By Lemma~\ref{lem:integral}, the integral in \eqref{integral}
is therefore at least
\[
 \int_{2an}^\infty e^{-t}(t/n-2a)^n\,dt-(3a)^n
 =e^{-2an}n!/n^n-(3a)^n>0
\]
by $n!\ge(n/e)^n$ and $e^{-1-2a}>3a$.
\end{proof}

\subsection{The tree of identifications}\label{sec:layers}

Fix $x\in U$ and the $q$ domain trees in a term of $k_{x,U}$.
They have $m$ edges and $v=m+q\le\min\{n,2m\}$ vertices in all.
Order the vertices of each tree. In each piece after the first,
identify the first vertex whose label occurs in the preceding layer
with its unique partner there. Mark all earlier vertices of that
piece. The partners give a rooted tree on the pieces, recovering
their layers by depth. Gluing at one vertex per attachment gives
a tree $Q$ with $m$ edges. Discard choices identifying two vertices
in one layer.

Each identification class is a chain. Each occurrence has at most one
predecessor, and two successors would lie in one layer. Thus $u\in V(Q)$
occurs once per layer in an interval $[l_u,r_u]$. Only the first
occurrence can be marked, since all later ones were chosen for
identification. With $\epsilon_u$ its mark indicator put
\[
 I_u=[2l_u-\epsilon_u,2r_u+1]\cap\mathbb Z,\qquad b_u=|I_u|.
\]
An edge from layer $i$ has index $j=2i$, in both endpoint intervals.
A labeling $y:V(Q)\to[n]$ is \emph{legal} if $y_u\ne y_v$ whenever
$u\ne v$ and $I_u\cap I_v\ne\varnothing$. Put
\[
 \mathcal S(Q)=\sum_{y\ \mathrm{legal}}\prod_{uv\in E(Q)}W_{y_u y_v},
 \qquad \mathcal D=\prod_S\prod_{z\in V(S)}\deg_S(z)! ,
\]
where $S$ ranges over the original domain trees.

\begin{auxlemma}\label{lem:identifications}
For fixed identification choices, the contribution to $k_{x,U}$ is
$(-1)^{q-1}n^{-q}\mathcal S(Q)$. There are at most
$v^{q-1}\prod_S |V(S)|\le q!\,\mathrm e^v2^v$ choices.
\end{auxlemma}
\begin{proof}
Even indices enforce injectivity within layers. For $r_u<l_v$,
the intervals meet exactly when $l_v=r_u+1$ and $\epsilon_v=1$.
This forbids precisely the earlier matches excluded by the choice
of the identified vertex. Thus the legal labelings recover exactly
the layer sequences with these choices. Each piece contributes
a factor $n^{-1}$, and the edges of $Q$ retain their weights.

The first piece is determined by $x$. Each other piece has at most
$|V(S)|$ choices for the identified vertex and at most $v$ for its
partner. The bound follows from $v^q/q!\le\mathrm e^v$ and
$\prod_S |V(S)|\le 2^v$.
\end{proof}

\subsection{Two complementary estimates}\label{sec:two}

Root $Q$ at $o$. At each vertex order the child edges of each index
in a separate list. An edge $e$ has index $j$, position $p_e$ in a list
of size $a_e$, and height $r$, the maximum length of a downward path
starting with $e$. Each list belongs to one original vertex, so
$\prod_e a_e\le \mathrm e^m\prod_e p_e\le \mathrm e^m\mathcal D$ by $a^a\le \mathrm e^a a!$.

Since each occurrence contributes two indices and at most one mark,
$\sum_u b_u\le3v\le6m$. For $j\in\mathbb Z$ put
\[
 m_j=\#\{u:j\in I_u\},\qquad M_j=\min\{n,\textstyle\sum_i 2^{-|i-j|}m_i\},
 \qquad w_{jr}=\max\{\delta^{2r},M_j/n\}\quad(r\ge0).
\]
Smoothing the counts $m_j$ lets us change indices along a path.
We have $\sum_j M_j\le18m$, $M_i\le2^{|i-j|}M_j$ and $w_{j0}=1$.
Give each edge of index $j$ and height $r$ the two factors
\[
 \gamma_e=\gamma_{jr}=\sqrt{w_{jr}/w_{j,r-1}},\qquad
 \tau_e=\tau_{jr}=\delta/\gamma_{jr}.
\]
Both lie in $[\delta,1]$. For an edge set $I$ write
$\gamma(I)=\prod_{e\in I}\gamma_e$. If $I$ is a downward path of
length $k$ starting with $\gamma_e<1$, then $w_{j,r-1}=\delta^{2r-2}$
and $k\le r$, whence
\begin{equation}\label{budget}
 \gamma(I)\ge\gamma_e\delta^{k-1}\ge\max\{\delta^k,\sqrt{M_j/n}\}.
\end{equation}
As $\delta^{2r}$ crosses $M_j/n$, the pair of factors changes from
$(\delta,1)$ to $(1,\delta)$, with at most one intermediate height
to preserve \eqref{budget}.

\Needspace{7\baselineskip}
\begin{lemma}\label{key}
For every tree $Q$ obtained in Subsection~\ref{sec:layers},
\[
 |\mathcal S(Q)|\le nC^m\mathcal D
 \min\left\{\prod_e\gamma_e,\prod_e\tau_e\right\}.
\]
In particular, $|\mathcal S(Q)|\le nC^m\mathcal D\,\delta^{m/2}$.
\end{lemma}

\section{The proof of the main theorem}\label{sec:main-proof}

Subsections~\ref{sec:short} and~\ref{sec:heights} prove the two
bounds in Lemma~\ref{key}. In Subsection~\ref{sec:transfer} we sum
over components and apply Lemma~\ref{peel} to prove Theorem~\ref{main}.
We prove Lemma~\ref{regular} in Subsection~\ref{host}.

\subsection{A Steiner multicut expansion on the universal cover}\label{sec:short}

\subsubsection{Projected and lifted labels}

Fix a root label and order all neighbourhoods. On each edge away from
$o$ a fair coin chooses between a local step with a uniform neighbour
index and a fresh uniform label. All trials are independent. Put
$\sigma=(-1)^{\#\{\text{uniform steps}\}}$. Since $\|W\|<1$, $H$ is
connected. Reserve a copy of its universal cover, the $d_H$-regular tree,
for each vertex of $Q$. At the root and after each uniform step use
a fixed lift of the label in the current vertex's own copy. Local steps
lift uniquely by the neighbourhood bijection. The lifted kernel
$\widetilde P$ on the disjoint union has norm at most $2/\sqrt{d_H}\le\delta$.
Indeed, summing over children has norm at most $\sqrt{d_H}$ by disjointness,
and adjacency adds its transpose.
We \emph{reduce} a walk by successively cancelling immediate reversals.
Within a copy, two lifts agree exactly when the projected walk
between them reduces to the empty walk.

\begin{lemma}\label{cut}
For each forbidden equality $y_u=y_v$ with $I_u\cap I_v\ne\varnothing$
and $u\ne v$, specify the path $[u,v]$ if the lifts agree and the
subtree $[o,u]\cup[o,v]$ otherwise. An edge set meeting all specified
subtrees is a \emph{Steiner multicut}, or simply a \emph{cut}. Put $C_*=\sum_{S\ {\rm cut}}(-1)^{|S|}$.
The sum of products of edge weights over legal extensions of the root label is
$2^m\E[\sigma C_*]$.

If $C_*\ne0$, some cut $S$ has the following property. Call the components
of $Q-S$ blocks, rooted at the block $B_0$ of $o$. Each edge $e$ lies in
a specified subtree meeting $S$ just once, on an edge from the block
containing the parent of $e$ to a child block.
\end{lemma}
\begin{proof}
A path is missed precisely when its endpoints are in the same block.
A union of two root paths is missed precisely when both endpoints
remain in $B_0$. Thus a cut is equivalent to legality in projections
in $B_0$ and in lifts in every other block. The empty-set term in
$2^m\E[\sigma C_*]$ gives the desired sum by expanding $W=P-\Pi$.

Fix a nonempty edge set $S$ and a deepest edge $s\in S$. Expose
all trials outside the branch starting with $s$ and fix the coins
strictly below $s$. The descendants form one block. For any starting
lift there, the probability of legality in lifts is the same. Indeed,
the local components occupy distinct copies, and within each the test
depends only on equalities in a branching walk on a vertex-transitive
tree. The other blocks are unchanged. Hence the two coin outcomes
on $s$ give the same probability of a cut and opposite signs.

Scan edges in postorder, removing an edge from the cut whenever possible.
Choose a minimal output $S$ with nonzero signed sum of inputs.
An input $S\cup T'$, with $T'$ disjoint from $S$, gives this output
exactly when each $s\in S$ has a specified subtree meeting $S$ only
at $s$ and avoiding all members of $T'$ scanned after $s$. Indeed,
earlier extra edges have already been removed when $s$ is tested.
In particular, every $e\notin S$ lies in a specified subtree meeting
$S$ only at some earlier $s$. Otherwise toggling $e$ would affect none
of these tests, pairing all inputs with opposite signs.
Postorder excludes $s$ being an ancestor of $e$, so connectedness places
$e$ in the parent block of $s$. For $e\in S$ use minimality.
\end{proof}

\subsubsection{Returns with distinct lifts}

\begin{auxlemma}\label{lem:return}
From any vertex $x$ of $H$, a simple random walk of length $k\ge1$
returns to $x$ with nonempty reduction with probability at most
\[
 C^k\bigl(n^{-1}+n^{-1/2}\delta^{k/2}\bigr).
\]
\end{auxlemma}
\begin{proof}
Record a length-$k$ walk from $x$ by pushing steps on a stack and
popping on reversal. For a prescribed reduced walk of length $h$,
an operation string fixes which $h$ pushes survive. Those pushes and
the $(k-h)/2$ pops are forced, and summing over the other pushes costs
at most one. The probability of this reduction is thus at most
$2^k d_H^{-(k+h)/2}$ after summing over strings.

For a nonempty reduced return, delete the simple cycle of length $s$
ending at the first repeated vertex. The remaining walk is closed and
may backtrack. There are $d_H^{h-s}(P^{h-s})_{xx}$ possible remaining walks
and at most $(h-s+1)\max_y N_s^H(y)$ ways to reinsert the cycle.
Since $\girth(H)>g$, we have $s>g$ and $n<(240D)^s$. Thus
Lemma~\ref{regular} and $\log D/D\le\sqrt{\delta/(240D)}$ for
large $D$ give
\[
 d_H^{-s}\max_y N_s^H(y)\le C^s(n^{-1}+n^{-1/2}\delta^{s/2}).
\]
Using $(P^j)_{xx}\le n^{-1}+\delta^j$ for $j\ge0$ and
$2/\sqrt{d_H}\le\delta$, we bound the probability for fixed $h,s$ by
\[
 C^k\delta^{k-h}(P^{h-s})_{xx}d_H^{-s}\max_y N_s^H(y)
 \le C^k\delta^{k-h}(n^{-1}+\delta^{h-s})
                 (n^{-1}+n^{-1/2}\delta^{s/2}).
\]
Summing over $1\le h\le k$ and $3\le s\le\min\{h,n\}$ with $s>g$,
and using $k-s/2\ge k/2$, proves the bound.
\end{proof}

\begin{auxlemma}\label{lem:fork}
Let $I$ be the union of two downward paths with distinct endpoints
and the same first edge $e$, where $\gamma_e<1$. Condition on the
trials in a connected subtree containing $o$ and meeting $I$ only
at its initial vertex. The probability that the endpoints have
equal projections and unequal lifts is at most $C^{|I|}\gamma(I)$.
\end{auxlemma}
\begin{proof}
Expose the common stem and fix the coins on both arms. If either
arm has a uniform step, the projections agree with probability $1/n$.
Otherwise, by symmetry of $P$, traversing one arm and then the
reverse of the other preserves the product of the step probabilities.
When the projections agree, this walk is closed and its reduction is
nonempty precisely when the terminal lifts differ.

Let $a,b$ be the arm lengths, one of which may be zero. Applying
\eqref{budget} to both paths and then to the longer one alone gives
\[
 \gamma(I)\ge\max\{1/n,n^{-1/2}\delta^{\min(a,b)}\},
\]
since $M_j\ge1$ for the index $j$ of $e$ and the product on the
common stem is at most one. Apply Lemma~\ref{lem:return} with
$k=a+b$ and use $\min(a,b)\le(a+b)/2$.
\end{proof}

\subsubsection{Exposing two paths at a time}

\begin{lemma}\label{expose}
For every root label, $\Pr(C_*\ne0)\le C^m\mathcal D\prod_e\gamma_e$.
\end{lemma}
\begin{proof}
For a given cut expose a connected subtree from $o$. An edge to an unexposed
child of an exposed vertex is on the frontier. Break all ties by a
fixed order. Take a frontier edge with $\gamma_e=1$ singly whenever
possible. Otherwise take a frontier edge $e$ for which the block $B$
of its parent has greatest depth in the contracted tree.
Compare projections from $B_0$ and lifts from other blocks.

\emph{Constructing a record.}
Given a realization with $C_*\ne0$, fix a cut as in Lemma~\ref{cut}.
Whenever $\gamma_e<1$, choose a witnessing subtree for $e$.
It is contained in $B$ and a single child block, since it meets the
cut on just the edge joining them. Denote its conflicting pair by $u,v$.
A witness with unequal lifts contains $o$, so then $B=B_0$.
At least one endpoint lies below $e$. If both do, their lifts must
differ, since $[u,v]$ then avoids $e$. Expose in this case the union
of their paths from the parent of $e$ as a \emph{fork}. Otherwise
expose the path to the lower endpoint as a \emph{segment}. The other
endpoint is already exposed or is reached by a second segment from
the frontier. In the latter case its starting vertex lies on $[u,v]$,
hence in $B$ or a child block, and so in $B$ by maximal depth.
The two segments lie in disjoint unexplored subtrees. All segments
and forks start with $\gamma<1$. The matched labels agree
in the coordinates of $B$ because unequal lifts require $B=B_0$.

Record the cut and the partition into singletons, segments and forks
with marked fork endpoints, leaving the partners of segments unspecified.
Each part has a unique initial edge, since a fork has $e$ in its stem.
There are at most $C^m$ records. Each edge specifies its kind, whether
it continues the part entering its parent, and two bits for cut
membership and an endpoint mark.

\emph{Bounding a fixed record.}
Run the frontier rule under the original product law, without
conditioning on the choice of record. The rule selects the first
part. For a segment, branch \emph{before} sampling over all partners
defined below. Each history specifies only past choices and exposed
trials, so unexposed trials remain independent. Discard histories
inconsistent with the record. Require only the indicated matches,
intersection of the matched intervals and legality within each block
in its own coordinates. Every outcome with $C_*\ne0$ succeeds for
some record and history.

For a fork $I$ the required match has equal projections and unequal
lifts, so Lemma~\ref{lem:fork} bounds its conditional probability
by $C^{|I|}\gamma(I)$.

For each segment $I$ of length $k_I$, initial index $j_I$ and initial
list size $a_I$, let $t_I$ sum $b_u$ over vertices entered and put
$c_I=2^{4t_I}a_I\gamma(I)$. A partner $J$ is a different unexposed segment
starting on the frontier from $B$ or an exposed target in $B$ or its children.
Its terminal interval must meet that of $I$. Count each target label
in $B$'s coordinates once, using its first eligible occurrence, since
later moves use no information about this choice. For a target put
$k_J=t_J=0$, $a_J=c_J=1$ and take $j_J$ in the intersection.
Write $x_I,x_J$ for the starting labels in $B$'s coordinates,
using the target label for a fixed match. With $\ell=k_I+k_J$,
the conditional probability of equality alone is
\[
 q_{IJ}=K_{B,\ell}(x_I,x_J),\qquad
 K_{B,\ell}=
 \begin{cases}
 ((P+\Pi)/2)^\ell=\Pi+(W/2)^\ell,&B=B_0,\\
 (\widetilde P/2)^\ell,&B\ne B_0.
 \end{cases}
\]
This follows by symmetry and independence. For a match in lifts
any uniform step on a segment puts its endpoint in a fresh copy,
precluding equality. Thus all $\ell$ steps must be local, giving
the factor $2^{-\ell}$.

Put $A_I=\sum_J q_{IJ}/(c_Ic_J)$ at a first segment $I$. Divide the
conditional mass of each matching extension via $J$ by $c_Ic_J e^{A_I}$.
Even counting overlapping choices separately, the new outgoing mass
is at most $A_Ie^{-A_I}\le1$. Divide fork transitions by their bounds
and leave singletons unchanged. The resulting masses $\widehat p(\mathcal H)$
of complete histories sum to at most one. The original mass of a
successful history $\mathcal H$ is the probability of its coins and labels,
\[
 p(\mathcal H)=\widehat p(\mathcal H)\exp\Big(\sum_{I\ {\rm first}} A_I\Big)
 \prod_{I\ {\rm segment}}c_I
 \prod_{I\ {\rm fork}} \big(C^{|I|}\gamma(I)\big).
\]
Sum over successful histories, allowing repetitions of an outcome. Since
$\sum_I t_I\le6m$ and $\prod_I a_I\le e^m\mathcal D$, it remains
to bound the exponent by $O(m)$ along each successful history.

\emph{Summing over partners.}
Fix a successful history and use its final labels throughout. This
also controls the alternatives to every chosen partner, since all
candidate starting labels were exposed when that choice was made.
Let $Z_{B,h}$ consist of the labels in $B$ and
its children at vertices whose intervals contain $h$, in $B$'s coordinates.
For $U_{B,j}=\sum_h2^{-|h-j|}\ind_{Z_{B,h}}$ we have
$\|U_{B,j}\|_1\le3M_j$ and $\sum_{B,j}\|U_{B,j}\|_2^2=O(m)$,
since $|Z_{B,h}|\le m_h\le n$, $U_{B,j}\le3$ and each occurrence
counts for at most two blocks. Thus
$\sum_{B,j}\|U_{B,j}\|_1\le6\sum_u b_u$.
With $j=j_I$ and $b=|j-j_J|\le t_I+t_J$ by overlapping intervals,
\eqref{budget} and $M_{j_J}\ge2^{-b}M_j$ give
\[
 (c_Ic_J)^{-1}\le
 \frac{2^{-\ell-b}}{a_Ia_J}\min\{\delta^{-\ell},n/M_j\}.
\]
Indeed $4(t_I+t_J)\ge\ell+3b/2$, and a fixed target has
$1\ge\sqrt{M_{j_J}/n}$. For fixed $B,j$ let $\mathcal I$ be the first
segments from $B$ of index $j$, and $\mathcal J(I,\ell)$ the available
partners of length $\ell-k_I$. With $\ind_x$ a point mass,
\[
 \sum_{J\in\mathcal J(I,\ell)}
 \frac{2^{-|j-j_J|}}{a_J}\ind_{x_J}\le U_{B,j}\quad(I\in\mathcal I),
 \qquad \sum_{I\in\mathcal I}\frac{\ind_{x_I}}{a_I}\le U_{B,j}.
\]
Indeed legality in $B$ determines a parent from its index and label.
Each list of size $a$ supplies at most $a$ starts. For $\ell=k_I$
only distinct fixed targets occur. By entrywise nonnegativity the two
bounds give $\sum_{I\in\mathcal I}A_I$ at most
\[
 \sum_{\ell\ge1}2^{-\ell}\min\{\delta^{-\ell},n/M_j\}
 \langle U_{B,j},K_{B,\ell}U_{B,j}\rangle
 \le \|U_{B,j}\|_2^2+9\ind_{\{B=B_0\}}M_j .
\]
Indeed, the nonconstant part of the root kernel and the entire lifted
kernel have norm at most $\delta^\ell$, while the constant part costs
$\|U_{B_0,j}\|_1^2/M_j\le9M_j$. Summing gives $O(m)$, as required.
The $C^m$ choices of record are absorbed into the constant.
\end{proof}

\begin{proof}[Proof of the first bound in Lemma~\ref{key}]
Since $|C_*|\le2^m$, Lemmas~\ref{cut} and~\ref{expose} give
$|\mathcal S(Q)|\le nC^m\mathcal D\prod_e\gamma_e$ after summing
over the $n$ possible root labels.
\end{proof}

\subsection{An adaptive coefficient estimate}\label{sec:heights}

\subsubsection{Local variables for the labeling constraints}

For a polynomial in one variable put $\Lambda f=f(0)+f'(0)$. In
several variables we use the product of these functionals. A monomial
then contributes one if it is squarefree and zero otherwise.

\begin{auxlemma}\label{lem:coefficient}
For every polynomial $f$ in one variable and every $R>0$,
\begin{equation}\label{radius}
 |\Lambda f|\le (R^{-1}+R/4)\max_{|z|=R}|f(z)|.
\end{equation}
\end{auxlemma}
\begin{proof}
For nonconstant $f$, normalize the maximum to one. Schwarz--Pick applied to $f(Rz)$
bounds the left side by $u+(1-u^2)/R\le R^{-1}+R/4$, with $u=|f(0)|$.
The constant case follows from $R^{-1}+R/4\ge1$.
\end{proof}

We may fix the variables successively at maximizing points, choosing
each radius after the previous evaluations. At each step apply
Lemma~\ref{lem:coefficient} to the polynomial obtained by applying $\Lambda$ in
the remaining variables. Radius two costs nothing.

Give $u$ with label $x$ the factor $\psi_u(x)=\prod_{i\in I_u}Z_{i,x}$.
This tests legality by squarefreeness. For each edge of index $j$,
height $r$ and position $p$ with parent label $x$ insert also
$\xi_{j,r,p,x}$. In a legal labeling $j,x$ determine the parent and
$p$ determines the edge, so the extra variables preserve the test.

\subsubsection{The recursion on rooted subtrees}

Give $o$ a fictitious incoming edge in one of its original layers.
Group descendant trees by isomorphism preserving the incoming index,
intervals, edge indices and the orders in the lists. Only the parent
records the position of the incoming edge. A type $t$ has incoming
index $j$ and height $r$ measured from its parent. If its root
has $a$ children of types $t_e$, define, for a large absolute $L$,
\[
 g_t(x)=L^{-a-1}\psi_t(x)
 \prod_{e=(i,u,p)}\frac{\xi_{i,u,p,x} A_{t_e}(x)}p,\qquad
 A_t=Wg_t/\tau_{jr},
\]
where $\psi_t$ is the root factor and the product uses the index, height
and position of each child edge. Expanding from the full type $t_0$ gives
\begin{equation}\label{recover}
 \mathcal S(Q)=L^{2m+1}\Big(\prod_e p_e\tau_e\Big)
             \Lambda\Big(\sum_x g_{t_0}(x)\Big)
\end{equation}
with the product over actual edges. Indeed, each edge contributes
$W_{xy}/(p_e\tau_e)$ times its extra variable. The exponent of $L$
counts the $m+1$ vertices and their $m$ children in all.

\subsubsection{Choice of radii}

\begin{lemma}\label{messages}
One can choose the radii in \eqref{recover} with total cost $\exp(O(m))$
so that $|g_{t_0}(x)|\le1$ at every allowed evaluation.
\end{lemma}
\begin{proof}
For the set $\mathcal T_{jr}$ of distinct types with indices $j,r$,
put $B_{jr}=\sum_{t\in\mathcal T_{jr}}|g_t|^2$ and
$C_{jr}=\sum_{t\in\mathcal T_{jr}}|A_t|^2$.
Fix the $Z$ variables on circles of radius two, then in increasing
order of height use
\[
 R_{j,r,p,x}=\min\{2,p\,2^{-r/2}/\sqrt{C_{jr}(x)}\}
\]
for $\xi_{j,r,p,x}$, taking two when the denominator vanishes.
Only lower heights enter $C_{jr}$. At a fixed position $p$ of
index $j$, set $U_{jr}=\min\{4C_{jr},2^{-r}\}$ pointwise. Then
\[
 \sum_{r\ge1}\sum_{t\in\mathcal T_{jr}}
 \left|\frac{\xi_{j,r,p,x}A_t(x)}p\right|^2
 \le\sum_{r\ge1}U_{jr}(x)\le1,
\]
where unused variables may be added since $\Lambda 1=1$.
We prove by induction that
\begin{equation}\label{norms}
 16\|B_{jr}\|_\infty\le2^{-r},\qquad
 16\|B_{jr}\|_1\le n4^{-r}w_{j,r-1},\qquad
 16\|C_{jr}\|_1\le n4^{-r}w_{jr}.
\end{equation}
The last bound follows from the second by summing
$\|A_t\|_2^2\le(\delta/\tau_{jr})^2\|g_t\|_2^2
=(w_{jr}/w_{j,r-1})\|g_t\|_2^2$ over the types in $\mathcal T_{jr}$.

Every original layer at the root of a type contributes an incident
edge. Thus its interval has size at most $3(a+1)$ and
$|\psi_t|^2\le64^{a+1}$. A leaf has interval $[j,j+1]$ or
$[j-1,j+1]$, so $B_{j1}\le128/L^2$, proving the base case.
At height $r+1$,
the root interval containing $j$, the child counts at its even indices
and the position of a distinguished tallest child have at most $C^{a+1}$
choices, since the counts form a weak composition of $a$ into at most
$a+1$ parts. These data and the ordered child types determine the type.
Allowing independent choices of child types in each position can only
increase the sum of squared products. The distinguished child has
height $r$ and some index $i$, so this sum is at most $U_{ir}$, as
all other positions cost at most one. By induction
\[
 \|U_{ir}\|_\infty\le2^{-r},\qquad
 \|U_{ir}\|_1\le n4^{-r}2^{3(a+1)}w_{jr}/4 ,
\]
using $|i-j|\le3(a+1)$. Multiplying by $(64C/L^2)^{a+1}$ and summing
over $a\ge1$ proves both bounds for $B_{j,r+1}$, taking $L$ large
enough that $\sum_{a\ge1}(512C/L^2)^{a+1}\le1/32$.

If $w_{jr}>M_j/n$ then $\tau_{jr}=1$. The absolute row sums of $W$
are at most two, so the triangle inequality in $\ell^2$ over types
gives $C_{jr}(x)\le4\|B_{jr}\|_\infty\le 2^{-r}/4$ in this case. Hence $R<2$ requires
$w_{jr}=M_j/n$. Such a variable costs at most
$2/R^2=2^{r+1}C_{jr}(x)/p^2$ in logarithm by \eqref{radius}.
Summing by \eqref{norms} costs $O(\sum_{j,r,p}M_j2^{-r}/p^2)=O(m)$.
The pointwise bound in \eqref{norms} proves the assertion.
\end{proof}

\begin{proof}[Proof of the second bound in Lemma~\ref{key}]
By \eqref{recover}, Lemma~\ref{messages} and $\prod_e p_e\le\mathcal D$,
\[
 |\mathcal S(Q)|\le nC^m\mathcal D\prod_e\tau_e .
\]
Taking the geometric mean with the first bound and using
$\gamma_e\tau_e=\delta$ gives the factor $\delta^{m/2}$.
\end{proof}

\subsection{The deletion criterion and the proof of Theorem~\ref{main}}\label{sec:transfer}

\begin{auxlemma}\label{lem:ordered}
For each $x\in V(T)$ and $j\ge1$, the sum of
$\prod_{z\in V(S)}\deg_S(z)!$ over all $j$-edge subtrees $S$ of $T$
that contain $x$ is at most $(8\Delta)^j$.
\end{auxlemma}
\begin{proof}
Root each subtree at $x$. Replacing the degree factorials by
factorials of the child counts costs at most $2^j$, since
$k+1\le2^k$ at each nonroot vertex with $k$ children.
The remaining weight counts orderings of the children. The contour
walk gives at most $4^j$ plane shapes, each with at most $\Delta^j$
placements in $T$.
\end{proof}

\begin{proof}[Proof of Theorem~\ref{main}]
Take $D=\lceil A\Delta^4\rceil$ for a sufficiently large absolute
constant $A$ and set $C=100(A+1)$ in Theorem~\ref{main}. Then
$\lambda(G)/d\le1/(100D)$, so Lemma~\ref{regular} applies.
Fix $x\in V(T)$ and put $a=1/16$ as in Lemma~\ref{peel}.

For $q$ fixed domain trees with $m$ edges and $v=m+q$ vertices in all,
Lemmas~\ref{lem:identifications} and~\ref{key} bound the total
contribution to $|k_{x,U}|a^{-v}$ by
\[
 q!\,\mathrm e^v2^v n^{-q}a^{-v}\,nC_1^m\mathcal D\,\delta^{m/2}
 \le n^{1-q}q!(C_2\sqrt\delta)^m\mathcal D,
\]
where $C_1,C_2$ are absolute constants and $v\le2m$.

Put $h=\sum_{j\ge1}(K\Delta\sqrt\delta)^j$ with $K=8C_2$.
By Lemma~\ref{lem:ordered}, the component containing $x$ contributes
at most $h$. Summing over a root gives
at most $nh$ for each other component. We sum over ordered choices for these $q-1$ components,
drop the disjointness condition and divide by $(q-1)!$, as in
\cite[Section~5.2.2]{HZ}. This gives
\[
 \sum_{U\ni x}|k_{x,U}|a^{-|U|}
 \le\sum_{q\ge1}\frac{n^{1-q}q!}{(q-1)!}h(nh)^{q-1}=\sum_{q\ge1}qh^q.
\]
Since $\Delta\sqrt\delta\le\sqrt{C_0}A^{-1/4}$, we may choose $A$
so that $h\le1/4$. Then $\sum_{q\ge1}qh^q=h/(1-h)^2<1$.
Lemma~\ref{peel} gives an embedding of $T$ in $H\subseteq G$.
\end{proof}

\subsection{Proof of the regular spanning subgraph lemma}\label{host}

\subsubsection{Weighted sampling}

Assume the hypotheses of Lemma~\ref{regular} and put $g=\log_{240D}n$.
Since $\operatorname{tr}(A_G^2)=nd$, we have
$\lambda(G)^2\ge d(n-d)/(n-1)\ge1$ and $d\ge100D$. Independently
keep each edge in either direction with probability $p=D/d$ each,
discarding it otherwise. Let $M$ be the directed adjacency matrix
and $B$ the underlying graph. We exclude short cycles as in
Benjamini, Fr\k{a}czyk and Kun~\cite{BFK} and use slowly varying
weights to control the degrees.

\begin{lemma}\label{tilt}
Let $\mathcal C$ consist of the simple cycles in $G$ of length at
most $g$. Define
\[
 f_v=\left(1-\frac{|d_v^+-D|+|d_v^--D|}{100\sqrt D}\right)_+,\qquad
 Z(U,\mathcal A)=\E\left[\prod_{v\in U} f_v
                  \prod_{C\in\mathcal A}\ind_{\{C\not\subseteq B\}}\right],
\]
where $d_v^\pm$ are the out- and in-degrees, $U\subseteq V(G)$ and
$\mathcal A\subseteq\mathcal C$. Then $Z(U,\mathcal A)\ge e^{-2n}$.
Under the resulting normalized law, any $s$ prescribed edges
belong to $B$ with probability at most $(8p)^s$.
\end{lemma}
\begin{proof}
Since $(A_G^s)_{vv}\le d^s/n+\lambda(G)^s$ and $(240D)^s\le n$ for
$s\le g$, we have for every $v$
\begin{equation}\label{smallcycles}
 \sum_{3\le s\le g}(8p)^s(A_G^s)_{vv}
 \le\sum_{s\ge3}(30^{-s}+0.08^s)<0.01 .
\end{equation}
For $U=\varnothing$ exclude the cycles successively. Forcing one
cycle can only decrease the probability of avoiding earlier ones,
as all other edges retain their law. Hence
$Z(\varnothing,\mathcal A)\ge\prod_{C\in\mathcal A}(1-(2p)^{|C|})\ge e^{-n}$
by \eqref{smallcycles} summed over vertices and $1-u\ge e^{-2u}$
for $0\le u\le1/2$.

We prove $Z(U,\mathcal A)\ge\tfrac12 Z(U\setminus\{u\},\mathcal A)$
for $u\in U$ by induction on $|U|$, uniformly in $\mathcal A$.
At each stage, including $U=\varnothing$, this gives the edge bound.
Deleting all endpoint factors costs at most $2^{2s}$ in normalization.
Forcing the edges leaves the other vertex factors unchanged and can
only decrease the cycle indicators, giving $2^{2s}(2p)^s$.

For $v\notin U$ put $\mathcal A'=\{C\in\mathcal A:v\notin C\}$.
Write $\E_*$ for expectation under the law with weights $(U,\mathcal A')$.
By induction and \eqref{smallcycles} the probability that some omitted
cycle occurs under this law is at most $0.01$. For either direction write
$d_v^\pm-D=\sum_{e\ni v}(X_e-p)$ with $X_e$ the corresponding arc
indicator. Deleting the opposite endpoint factor bounds
$\E_*[(X_e-p)^2]$ by $2p$. For distinct incident edges fix all other
trials under the original product law. Each trial affects only its
own opposite endpoint factor $f_u$ (one if absent), since no remaining
cycle contains $v$. Changing the trial alters the sum of absolute
deviations by at most two. Averaging over that trial alone gives
\[
 |\E[(X_e-p)f_u]|=p\,|\E[f_u\mid X_e=1]-\E f_u|
 \le 2p/(100\sqrt D).
\]
The two averages multiply since the opposite endpoints differ.
Deleting both factors costs at most four in normalization, so
$\E_*[(d_v^\pm-D)^2]\le2dp+4d(d-1)(2p/(100\sqrt D))^2\le3D$.
Thus $\E_*(1-f_v)\le2\sqrt3/100$. Restoring the omitted cycles gives
\[
 Z(U\cup\{v\},\mathcal A)\ge(1-0.01-2\sqrt3/100)Z(U,\mathcal A')
 \ge\tfrac12 Z(U,\mathcal A).
\]
This proves the induction and gives $Z(U,\mathcal A)\ge2^{-n}e^{-n}$.
\end{proof}

\subsubsection{Cycle counts and the operator norm}

Now take all factors and exclusions. Then $B$ has girth greater than
$g$ and $|d_v^\pm-D|\le100\sqrt D$. Weighting increases any event
probability by a factor of at most $e^{2n}$. All $o(1)$ terms are
uniform in $n$ as $D\to\infty$.

\Needspace{6\baselineskip}
\begin{lemma}\label{sample}
With positive probability $\|M-D\Pi\|\le C\sqrt D$ and, simultaneously,
for every vertex $v$ and every integer $g<s\le n$,
\begin{equation}\label{cycles}
 N_s^B(v)\le (CD)^s/n+(C\log D)^s.
\end{equation}
\end{lemma}
\begin{proof}
\emph{Cycle counts.}
Put $k=\lceil\log D\rceil$. By Lemma~\ref{tilt},
$\E[(N_s^B(v))^k]\le\sum (8p)^{|\bigcup_i E(C_i)|}$, where the sum
is over ordered $k$-tuples of simple $s$-cycles in $G$ starting at $v$. For a fixed union $Q'$ of previous cycles, the
sum of the factors for new edges is at most $(T_1^s)_{vv}$ with
$T_1=8pA_G+A_{Q'}$, since each cycle uses its edges once.
For $E=T_1-8D\Pi$ we have
$\|E\|\le 0.08+2k\le3k$ by the maximum degree of $Q'$. In
$T_1^s-E^s=\sum_{i=0}^{s-1}T_1^i(8D\Pi)E^{s-1-i}$ both $T_1$ and $E$ have
absolute row and column sums at most $16D+2k$. Each diagonal entry
of the difference is thus at most $s(8D/n)(16D+2k)^{s-1}$ in modulus,
giving
$(T_1^s)_{vv}\le(CD)^s/n+(3k)^s$. The moment is at most the $k$th
power of this bound. Since $ks\ge(\log n)/2$ for $s>g$ and large $D$,
increasing $C$ in \eqref{cycles} gives failure probability at most
$n^{-5}$ per pair $v,s$ by Markov's inequality.

\emph{Cuts.}
For $e_N(X,Y)=\ind_X^{\mathsf T}N\ind_Y$, $x=|X|$, $y=|Y|$, we claim
that with probability $1-o(1)$, simultaneously for all $X,Y$,
\begin{equation}\label{discrepancy}
 e_M(X,Y)\le A\bigl(Dxy/n+x+y+
          D^{1/3}(x^{1/3}y^{2/3}+x^{2/3}y^{1/3})\bigr)
\end{equation}
for a large absolute $A$. We check both $M$ and its transpose with
$1\le x\le y$.
A cut of size $t$ requires $t$ distinct underlying edges, even for
overlapping sets. Choosing arcs and using Lemma~\ref{tilt} gives
\[
 \Pr(e_M(X,Y)\ge t)\le(8e\mu/t)^t,\qquad
 \mu=p\,e_{A_G}(X,Y)\le Dxy/n+\sqrt{xy}.
\]
Put $u=Dx/y$, $z=\min(D,n/y)$ and take $t$ the ceiling of the right
side of \eqref{discrepancy}. If $u\le\sqrt z$, then
$\mu/y\le u/z+\sqrt{u/z}\le2z^{-1/4}$ and $t\ge Ay$.
Otherwise $t\ge A\max\{\mu,yz^{1/6}\}$ since the term
$D^{1/3}x^{1/3}y^{2/3}$ equals $yu^{1/3}$. Even for $\lceil t/2\rceil$
arcs the respective probability bounds are
\[
 (32e/(Az^{1/4}))^{Ay/2}\quad\text{and}\quad (16e/A)^{Ayz^{1/6}/2}.
\]
Both are at most $\exp(-cAy\log(ez))$ for large $A$.
For $y>n/D$ this absorbs the $\exp(O(y\log(en/y)))$ choices at each $y$.

For $y\le n/D$ it suffices to consider connected $B[X\cup Y]$.
Otherwise apply the bound in each component, transposing if necessary
as both sizes are at most $n/D$, and sum using H\"older for the mixed terms.
A violation forces a cycle, so $2y>g$. Specify a spanning tree of
$X\cup Y$ on $h\le2y$ vertices and their memberships in $X,Y$.
There are at most $n C^h d^{h-1}$ choices by rooting, ordering and
placing the tree in $G$. The probability bound $(8p)^{h-1}$ for its
edges cancels the factor $d^{h-1}$ up to $(8D)^{h-1}$. At least
$\lceil t/2\rceil$ further arcs are needed off the tree. The same
tail factor multiplies this cost by applying Lemma~\ref{tilt} to
the union of the two edge sets. Thus the sum is bounded by
$\sum_{2y>g} n(CD)^{2y}\exp(-cAy\log(eD))=o(1)$, since
$n<(240D)^{2y}$.

\emph{Operator norm.}
We use the Kahn--Szemer\'edi light and heavy pairs argument
as in \cite[Section~6]{CGJ}.
Take a $1/4$-net of the real unit sphere of size at most $9^n$.
For net vectors $f,h$ group the nonzero coordinates into $X_a,Y_b$
according to $\sqrt n|f_i|\in[a,2a)$, $\sqrt n|h_j|\in[b,2b)$,
with dyadic $a,b$. Write $s_a=a^2|X_a|/n$, $t_b=b^2|Y_b|/n$,
so each sequence sums to at most one. Put $c_{ij}=f_ih_j$ on pairs with $ab\le\sqrt D$ and zero elsewhere.
Before weighting the light part of $f^{\mathsf T}(M-pA_G)h$ is a sum of
independent centred terms, one per edge $ij$ of $G$. For
$Z_{ij}=c_{ij}M_{ij}+c_{ji}M_{ji}$ we have
$|Z_{ij}-\E Z_{ij}|\le8\sqrt D/n$ and
$\E Z_{ij}^2=p(c_{ij}^2+c_{ji}^2)$ by exclusivity. The bound on $\mu$
therefore bounds the total variance by
\[
 \frac{16}n\sum_{ab\le\sqrt D}(Ds_at_b+ab\sqrt{s_at_b})=O(D/n).
\]
Indeed, at each fixed product $ab$, Cauchy--Schwarz gives
$\sum\sqrt{s_at_b}\le1$. Bernstein's inequality at $L\sqrt D$ gives
failure probability at most $e^{-10n}$ for large absolute $L$,
enough for both nets and the factor $e^{2n}$, since
$9^{2n}e^{-10n}e^{2n}=o(1)$.

For $ab>\sqrt D$, both $N=M,pA_G$ satisfy \eqref{discrepancy}
and have row and column sums at most $2D$, by the weights for $M$
and the bound on $\mu$ for $pA_G$. With $r=\max(a/b,b/a)$ we get
\[
 \frac{ab}n e_N(X_a,Y_b)\le C\left(\sqrt D\,s_at_b+
 (s_a+t_b)\min\{r+(Dr)^{1/3},D/r\}\right).
\]
The density term gives $Ds_at_b/(ab)\le\sqrt D\,s_at_b$. For one of
the mixed terms, substitution gives
\[
 \frac{ab}{n} D^{1/3}|X_a|^{1/3}|Y_b|^{2/3}
 =(Da/b)^{1/3}s_a^{1/3}t_b^{2/3}\le(Dr)^{1/3}(s_a+t_b).
\]
For the alternative $D/r$, use just the row bound if $a\ge b$
and the column bound otherwise. For fixed $a$ the
minimum sums to $O(\sqrt D)$ over dyadic $b$ by splitting at
$r=\sqrt D$, and likewise with $a,b$ reversed. This bounds the heavy
contribution by $O(\sqrt D)$. Passing from net to sphere costs a
factor two, and $\|pA_G-D\Pi\|\le1/100$. All failure probabilities
sum to less than one for large $D$.
\end{proof}

\subsubsection{A regular factor}

\begin{proof}[Proof of Lemma~\ref{regular}]
Fix an outcome from Lemma~\ref{sample}. For some $\xi=O(D^{-1/2})$
all row and column sums differ from $D$ by at most $\xi D$ and
$\|M-D\Pi\|\le\xi D$. To obtain row and column sums
$a=\lfloor(1-3\xi)D\rfloor$ by deletion, send flow from the source
to each row and from each column to the sink with capacity $a$, using
unit capacities on the arcs from rows to columns. By integral max-flow
min-cut it suffices that $e_M(X,Y^c)\ge a(x-y)$ for all $X,Y$,
the rows and columns on the source side.
Assume $x>y$ and $x+y\le n$, transposing and replacing $(X,Y)$ by
$(Y^c,X^c)$ if necessary. With $w=y/(x+y)$ the row bound and
$e_M(X,Y)\le D(xy/(x+y)+\xi x)$ give
\[
 \frac{e_M(X,Y^c)-a(x-y)}{D(x+y)}
 \ge w^2+\xi(1-4w)\ge\xi-4\xi^2\ge0 .
\]
The deleted matrix has maximum row and column sums at most
$(1+\xi)D-a=O(\sqrt D)$, so its norm is $O(\sqrt D)$.
No edge occurs in both directions. Adding the retained matrix to
its transpose therefore gives a simple spanning subgraph $H$ of $B$
with $d_H=2a=2D+O(\sqrt D)$ and
$\lambda(H)=\|A_H-d_H\Pi\|=O(\sqrt D)$. Hence $\lambda(H)/d_H=O(D^{-1/2})$.
Finally, $\girth(H)\ge\girth(B)>g$ and $N_s^H(v)\le N_s^B(v)$,
so \eqref{cycles} gives the required cycle bound.
\end{proof}

\Needspace{6\baselineskip}
\section*{Formal verification}

We have formalized the proof of Theorem~\ref{main} in Lean~4 using
Mathlib. The \href{\LeanRepositoryURL/blob/\LeanRevision/Checks/Statement.lean}{formal statements}
use the two equivalent operator norm formulations of the spectral
hypothesis given in Subsection~\ref{sec:host-statement}.
The source files, build instructions and a
\href{\LeanRepositoryURL/blob/\LeanRevision/docs/ProofGuide.md}{guide to the proof}
are available at \expandafter\url\expandafter{\LeanRepositoryURL}
(commit~\href{\LeanRepositoryURL/tree/\LeanRevision}{\texttt{281faa0}}).

\Needspace{6\baselineskip}
\section*{Acknowledgements}

This work was supported in part by the National Natural Science
Foundation of China under Grants 12371354 and W2521102, the
Montenegrin--Chinese Science and Technology Cooperation Project
under Grant 4-3, and the Science and Technology Commission of
Shanghai Municipality under Grant 25LN3200600.

\section*{Data availability statement}

No external dataset is required to verify the proofs in this article.

\end{document}